\documentclass[11pt]{amsart}

\usepackage[T1]{fontenc}
\usepackage{lmodern}
\usepackage[margin=1.1in]{geometry}
\usepackage{amsmath,amssymb,amsthm}
\usepackage{microtype}
\usepackage{tikz}
\usepackage[hidelinks]{hyperref}
\usepackage{xurl}

\newtheorem{theorem}{Theorem}

\newcommand{\R}{\mathbb R}
\newcommand{\Z}{\mathbb Z}
\newcommand{\RP}{\mathbb{RP}^1}
\newcommand{\PSL}{\mathrm{PSL}_2(\R)}
\newcommand{\PGL}{\mathrm{PGL}_2(\R)}
\newcommand{\hrw}{h_{\mathrm{RW}}}
\newcommand{\norm}[1]{\lVert #1\rVert}
\DeclareMathOperator{\tr}{tr}

\title[Furstenberg measures and barycentric subdivision]{Absolute continuity of Furstenberg measures\\ and barycentric subdivision}

\author{Joshua Paik}
\address{Independent researcher}

\author{Yitzchak Shmalo}
\address{Einstein Institute of Mathematics and the Rachel and Selim Benin School of Computer Science and Engineering, The Hebrew University of Jerusalem, Jerusalem, Israel. Research done in partnership with Axia (BRAG Research Partnership).}
\email{yitzchak.shmalo@mail.huji.ac.il}

\date{December 2026}

\begin{document}

\begin{abstract}
We announce AI proofs of two results. First, let $\mu$ be a finitely supported probability measure on $\PSL$ whose support generates a Zariski dense subgroup and whose distinct products of equal length are exponentially separated. If the random walk entropy and the Lyapunov exponent satisfy $\hrw>2\chi$, then the Furstenberg measure of $\mu$ is absolutely continuous. The constant $2$ is optimal, since the measure is singular when $\hrw<2\chi$. Second, the hitting measure of random barycentric subdivision of a triangle is absolutely continuous. This answers a question of McMullen, also raised by Diaconis and Miclo, and we deduce it here from the first result. The limiting position of the middle vertex in fact has a strictly positive and H\"older continuous density. The proofs were developed by AI agents working under our direction and have not yet been peer reviewed. They are given in full in~\cite{PSF,PSD,PSH}.
\end{abstract}

\maketitle

\section{The main theorem}

Let $\mu$ be a finitely supported probability measure on $\PSL$ whose support generates a Zariski dense subgroup. Let $g_1,g_2,\dots$ be independent with law $\mu$, and write $\mu^{*k}$ for the law of $g_1\cdots g_k$. By a theorem of Furstenberg~\cite{F} there is a unique probability measure $\nu$ on $\RP$ with $\nu=\sum_g\mu(g)\,g_*\nu$. This is the \emph{Furstenberg measure} of $\mu$. Two numbers govern it, the random walk entropy and the Lyapunov exponent:
\[
 \hrw=\lim_{k\to\infty}\tfrac1k H(\mu^{*k}),\qquad
 \chi=\lim_{k\to\infty}\tfrac1k\,\mathbb E\log\norm{g_1\cdots g_k}>0 .
\]
Here $H$ is Shannon entropy, logarithms are natural, and the norm is the operator norm of a lift to $\mathrm{SL}_2(\R)$. We say that $\mu$ has \emph{exponential separation} if there is $c>0$ such that, for all large $k$, any two distinct products of length $k$ are at distance at least $c^k$ in a fixed left invariant Riemannian metric. Different words may give the same product. Exponential separation is automatic when the matrices have algebraic entries \cite[Lemma~6.1]{HS}.

\begin{theorem}[{\cite[Theorem~1]{PSF}}]\label{thm:main}
Let $\mu$ be a finitely supported probability measure on $\PSL$ whose support generates a Zariski dense subgroup, and suppose that $\mu$ has exponential separation. If
\[
 \boxed{\;\hrw>2\chi\;}
\]
then the Furstenberg measure $\nu$ is absolutely continuous. Moreover, for every $A>0$, the part of $\nu$ at frequencies of order $e^N$, cut out by a fixed smooth annular cutoff dilated by $e^N$, has $L^1$ norm $O_{A,\mu}(N^{-A})$ as $N\to\infty$.
\end{theorem}

The threshold is sharp. A product of length $k$ typically contracts a small interval away from its repelling direction by $e^{-2\chi k}$ and carries $\hrw k$ units of information, so $\nu$ has dimension at most $\hrw/(2\chi)$ \cite[Remark~1.2]{HS}. Under exponential separation, therefore,
\[
 \hrw<2\chi\ \Longrightarrow\ \nu\text{ is singular},\qquad\qquad
 \hrw>2\chi\ \Longrightarrow\ \nu\text{ is absolutely continuous.}
\]
Only the case of equality is left open.

\subsection*{What was known}
Kaimanovich and Le Prince~\cite{KLP} conjectured that the Furstenberg measure of a finitely supported $\mu$ is always singular. B\'ar\'any, Pollicott and Simon~\cite{BPS} and Bourgain~\cite{Bo} disproved this by constructing absolutely continuous examples. Hochman and Solomyak~\cite{HS} then proved that exponential separation implies
\[
 \dim\nu=\min\Big\{1,\frac{\hrw}{2\chi}\Big\}.
\]
Thus $\nu$ has full dimension once $\hrw\ge2\chi$. A measure of full dimension can still be singular, and they pointed out that their theorem does not give absolute continuity \cite[Remark~1.2]{HS}. Kittle~\cite{K} proved absolute continuity when
\[
 \frac{\hrw}{\chi}>C\,\Big(\max\Big\{1,\log\frac{\log M_\mu}{\hrw}\Big\}\Big)^{2},
\]
where $M_\mu$ measures the rate of separation and $C$ depends on the size of the generators and on a nondegeneracy condition. Theorem~\ref{thm:main} replaces the right side by $2$. The rate of separation no longer matters, only that it is exponential.

The theorem concerns nondiscrete groups. If the group generated by $\mu$ is discrete, a ball of radius $r$ in the hyperbolic plane contains $O(e^{r})$ points of an orbit, and this forces $\hrw\le2\chi$.

\section{McMullen's question on barycentric subdivision}

Cut a triangle along its medians, keep one of the six pieces uniformly at random, and repeat. The shapes almost surely become flat~\cite{BBC,Ho}, but the position of the middle vertex between the other two keeps moving, and its law converges~\cite{DM}.

To describe one step, place the labelled vertices at $0,1,t$. The piece with vertices $0$, $\frac12$, $\frac{1+t}3$ is rescaled so that its first two vertices are $0$ and $1$. Its third vertex becomes
\[
 B(t)=\tfrac23(1+t).
\]
Relabelling the vertices acts on $t$ through the group $K$ of order six generated by $J(t)=1-t$ and $S(t)=1/t$. If the labels are shuffled at random before the first cut and again after every step, this one piece becomes a uniformly random one of the six. After the first shuffle, one step is therefore $t\mapsto AB(t)$ with $A$ uniform in $K$. In the upper half-plane a map of negative determinant acts by its formula applied to $\bar t$.

Let $g_1,g_2,\dots$ be independent and uniform on the six maps $AB$. The successive shapes form the forward chain $g_n\cdots g_1(t)$, which converges in law. The products in the other order, $g_1\cdots g_nz_0$, form a random walk on the hyperbolic plane that converges almost surely to a random point of the circle at infinity $\RP$. The law $\nu$ of that point is the \emph{hitting measure}. For each $n$ the two products have the same law, so $\nu$ is also the limit law of the forward chain. It is $K$-invariant and satisfies $\nu=\frac16\sum_{A\in K}(AB)_*\nu$.

\begin{figure}[t]
\centering
\begin{tikzpicture}[line cap=round,line join=round,scale=1]
% left: one step of the subdivision
\begin{scope}[scale=0.93]
\coordinate (P) at (0,0);\coordinate (Q) at (4.6,0);\coordinate (T) at (1.5,3.1);
\coordinate (G) at (2.0333,1.0333);
\fill[black!16] (P)--(2.3,0)--(G)--cycle;
\draw[black!60] (P)--(3.05,1.55) (Q)--(0.75,1.55) (T)--(2.3,0);
\draw[thick] (P)--(Q)--(T)--cycle;
\draw[thick] (P)--(2.3,0)--(G)--cycle;
\node[below] at (P) {$0$};\node[below] at (Q) {$1$};\node[above] at (T) {$t$};
\node[below] at (2.3,0) {$\frac12$};
\draw[black!60,thin] (2.1,1.06)--(3.95,1.95);
\node[right] at (3.9,2.05) {$\frac{1+t}3$};
\end{scope}
% right: density of the hitting measure; one sixth of the circle, repeated by symmetry
\newcommand{\sixth}{plot coordinates {
(0,0.98512) (0.25,0.98534) (0.5,0.98561) (0.75,0.98613) (1,0.98696) (1.25,0.98838) (1.5,0.99027) (1.75,0.99251)
(2,0.99550) (2.25,0.99873) (2.5,1.00201) (2.75,1.00473) (3,1.00808) (3.25,1.01173) (3.5,1.01490) (3.75,1.01793)
(4,1.02040) (4.25,1.02279) (4.5,1.02482) (4.75,1.02807) (5,1.03222) (5.25,1.03629) (5.5,1.04018) (5.75,1.04236)
(6,1.04353) (6.25,1.04565) (6.5,1.04641) (6.75,1.04674) (7,1.04777) (7.25,1.04894) (7.5,1.05004) (7.75,1.05140)
(8,1.05395) (8.25,1.05782) (8.5,1.06078) (8.75,1.06365) (9,1.06466) (9.25,1.06561) (9.5,1.06707) (9.75,1.06732)
(10,1.06703) (10.25,1.06477) (10.5,1.06394) (10.75,1.06308) (11,1.06225) (11.25,1.06037) (11.5,1.05802) (11.75,1.05371)
(12,1.05030) (12.25,1.04682) (12.5,1.04224) (12.75,1.03752) (13,1.03249) (13.25,1.02852) (13.5,1.02580) (13.75,1.02378)
(14,1.02242) (14.25,1.02083) (14.5,1.01979) (14.75,1.01893) (15,1.01831) (15.25,1.01747) (15.5,1.01720) (15.75,1.01651)
(16,1.01534) (16.25,1.01519) (16.5,1.01518) (16.75,1.01365) (17,1.01191) (17.25,1.01020) (17.5,1.00845) (17.75,1.00824)
(18,1.00855) (18.25,1.00757) (18.5,1.00678) (18.75,1.00463) (19,1.00222) (19.25,0.99996) (19.5,0.99669) (19.75,0.99284)
(20,0.98839) (20.25,0.98391) (20.5,0.98093) (20.75,0.97914) (21,0.97756) (21.25,0.97622) (21.5,0.97468) (21.75,0.97306)
(22,0.97207) (22.25,0.96966) (22.5,0.96702) (22.75,0.96515) (23,0.96331) (23.25,0.96087) (23.5,0.95867) (23.75,0.95604)
(24,0.95289) (24.25,0.95057) (24.5,0.94839) (24.75,0.94644) (25,0.94463) (25.25,0.94207) (25.5,0.93971) (25.75,0.93724)
(26,0.93498) (26.25,0.93246) (26.5,0.93055) (26.75,0.92877) (27,0.92720) (27.25,0.92570) (27.5,0.92435) (27.75,0.92323)
(28,0.92222) (28.25,0.92157) (28.5,0.92094) (28.75,0.92043) (29,0.92014) (29.25,0.91988) (29.5,0.91971) (29.75,0.91958)
(30,0.91945)}}
\begin{scope}[shift={(6.6,0)},x=0.04cm,y=18.5cm]
\begin{scope}[yshift=-16.65cm]
\foreach \k in {0,60,120} {
 \draw[thick,shift={(\k,0)}] \sixth;
 \draw[thick,shift={(\k+60,0)},xscale=-1] \sixth;}
\draw (0,1.075)--(0,0.9)--(180,0.9);
\foreach \x/\l in {0/\infty,30/2,60/1,90/{\frac12},120/0,150/{-1},180/\infty}
 {\draw (\x,0.9)--(\x,0.896);\node[below] at (\x,0.897) {$\l$};}
\foreach \y/\l in {0.9/0.90,0.95/0.95,1/1.00,1.05/1.05}
 {\draw (0,\y)--(-2,\y);\node[left] at (-2,\y) {\small$\l$};}
\end{scope}
\end{scope}
\end{tikzpicture}
\caption{Left: one step of barycentric subdivision. The shaded piece has vertices $0$, $\frac12$ and $\frac{1+t}3$. Right: the density of the hitting measure $\nu$ on the circle at infinity, relative to uniform angular measure, computed by iterating the transfer operator. It reproduces Figure~5 of McMullen's notes~\cite{Mc}. The ticks mark values of $t$, and the vertical axis does not start at zero.}
\label{fig:density}
\end{figure}
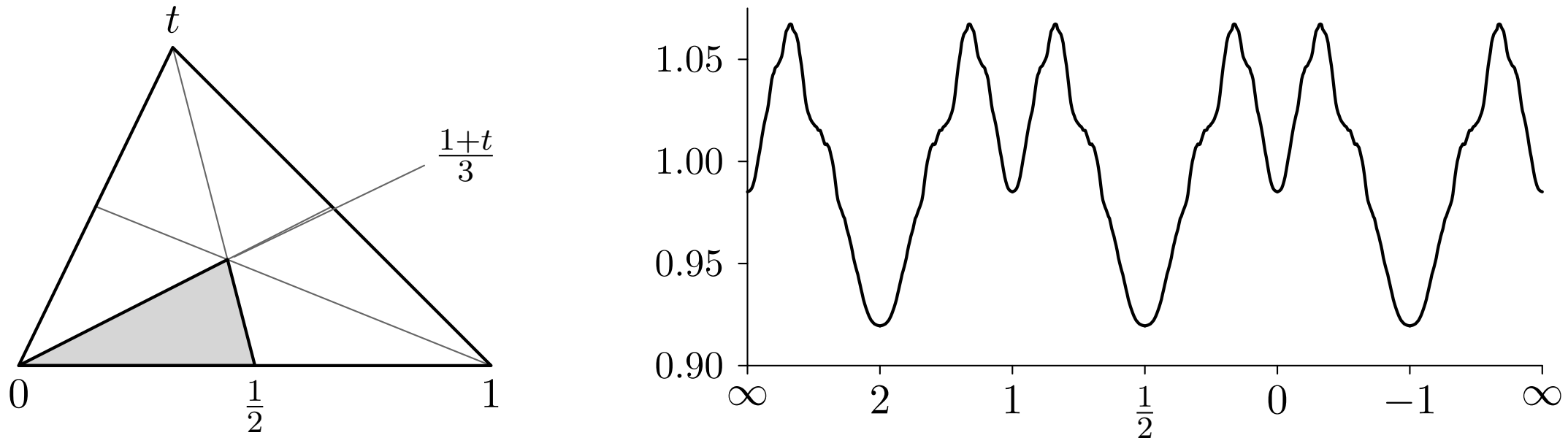

McMullen's question is whether $\nu$ is absolutely continuous. In notes from 2011 he plotted an approximation to $\nu$ (see Figure~\ref{fig:density}), observed that it appears to be, and suggested a possible route to a proof \cite[pp.~8--9]{Mc}. Diaconis and Miclo~\cite{DM} left open the same question for the limiting position $Z\in[0,\frac12]$ of the middle vertex, measured from the nearer end. The law of $Z$ is the image of $\nu$ under the map that sends a point to the representative of its $K$-orbit in $[0,\frac12]$.

\begin{theorem}\label{thm:bary}
The hitting measure $\nu$ of random barycentric subdivision is absolutely continuous, and so is the law of $Z$.
\end{theorem}

A direct proof, independent of Theorem~\ref{thm:main}, is in \cite[Theorem~1]{PSD}, stated there for the conjugate walk with steps $BA$. Here we deduce the result from Theorem~\ref{thm:main}. Some of the maps $AB$ reverse orientation, so the theorem does not apply to them as they stand. The symmetry of the problem removes this obstacle.

\begin{proof}[Proof from Theorem~\ref{thm:main}]
\emph{An orientation preserving walk.} Let $C=\{1,JS,(JS)^2\}$ be the subgroup of rotations, so that $K=C\cup CJ$, and put $B'=JBJ$. Since $J_*\nu=\nu$, we have $(RJB)_*\nu=(RB')_*\nu$ for $R\in C$. Hence
\[
 \nu=\frac16\sum_{R\in C}\big((RB)_*\nu+(RB')_*\nu\big).
\]
The six maps $RB$ and $RB'$ preserve orientation, so $\nu$ is stationary for the uniform measure $\mu$ on these six elements of $\PSL$. We check the hypotheses of Theorem~\ref{thm:main} for $\mu$, using the integral matrices
\[
 J=\begin{pmatrix}-1&1\\0&1\end{pmatrix},\qquad
 S=\begin{pmatrix}0&1\\1&0\end{pmatrix},\qquad
 B=\begin{pmatrix}2&2\\0&3\end{pmatrix},\qquad
 B'=\begin{pmatrix}2&-1\\0&3\end{pmatrix}.
\]

\emph{Separation.} The lift to $\mathrm{SL}_2(\R)$ of a product of length $n$ is $6^{-n/2}$ times an integral matrix. So if $g$ and $g'$ are distinct products of length $n$, the entries of $g^{-1}g'$ lie in $6^{-n}\Z$, and $g^{-1}g'$ differs from each of $\pm1$ by at least $6^{-n}$ in some entry. Near the identity of $\PSL$ the distance to the identity is comparable to the matrix distance from the nearer lift to $1$, and farther away it is bounded below. Since the metric is left invariant, this gives exponential separation.

\emph{Zariski density.} The group generated by the support contains $B$, which is hyperbolic because $\tr^2/\det=\frac{25}6>4$. It also contains $BJS$, for which $\tr^2/\det=\frac83$. This element is elliptic of infinite order, since $4\cos^2\theta$ is an algebraic integer whenever $\theta$ is a rational multiple of $\pi$. A subgroup of $\PSL$ that contains a hyperbolic element and an elliptic element of infinite order is Zariski dense.

\emph{Lyapunov exponent.} The group $K$ preserves the quadratic form $x^2-xy+y^2$. In the corresponding operator norm the elements of $C$ are isometries, and a direct calculation gives $\norm{6^{-1/2}B}^2=\norm{6^{-1/2}B'}^2=\frac{4+\sqrt7}3$. Hence
\[
 2\chi\le\log\frac{4+\sqrt7}3<0.796 .
\]

\emph{Entropy.} Let $g=R_1B_1\cdots R_nB_n$ be a random product, with $R_i\in C$ and $B_i\in\{B,B'\}$. Modulo $3$, both $B$ and $B'$ have rank one, with image the point $\infty$ and kernel the point $-1$. The group $K$ fixes $-1$ and permutes $0,1,\infty$. So $g$ is nonzero modulo $3$, and its image there is the point $R_1(\infty)$. Thus $g$ determines $R_1$, which is uniform on three values, and
\[
 H(g)=\log3+H(g\mid R_1)\ge\log3+H(g\mid R_1B_1)=\log3+H(R_2B_2\cdots R_nB_n).
\]
By induction $H(g)\ge n\log3$, so $\hrw\ge\log3>1.098$.

Therefore $\hrw>2\chi$, and Theorem~\ref{thm:main} shows that $\nu$ is absolutely continuous. So is the law of $Z$, its image under folding.
\end{proof}

The inequality holds with much room. For the original walk, \cite[Lemmas~3 and~4]{PSD} give the finer bounds $\hrw\ge1.259$ and $2\chi\le0.174$. They hold for $\mu$ as well. Let $u_K$ be the uniform measure on $K$ and $\pi_J=\frac12(\delta_1+\delta_J)$, and write products for convolutions. Since $J$ normalizes $C$,
\[
 \mu\,\pi_J=\pi_J\,\mu=u_K\delta_B\,\pi_J,\qquad\text{so}\qquad \mu^{n}\pi_J=(u_K\delta_B)^{n}\pi_J .
\]
The extra factor $\pi_J$ changes the entropy by at most $\log2$ and the log norm by a bounded amount, so the two walks have the same entropy and the same exponent. Hence $\hrw/(2\chi)>7$.

For this walk much more is true.

\pagebreak[3]
\begin{theorem}[{\cite[Theorem~1]{PSH}}]\label{thm:holder}
\samepage The density $\rho$ of $Z$ is strictly positive and H\"older continuous with exponent $\frac1{100}$ on the closed interval $[0,\frac12]$. In particular, uniformly over intervals $I\subset[0,\frac12]$ and points $z\in I$,
\[
 \Pr(Z\in I)=|I|\,\rho(z)+O\big(|I|^{1+1/100}\big).
\]
\end{theorem}

The same regularity holds for the folded law of the walk with steps $BA$ when the six maps have fixed unequal probabilities, each at most $1.00025/6$, and the density is then a real analytic function of the probabilities in the interior of this range. The proof does not use Theorem~\ref{thm:main}. It counts pairs of integral projective maps that are nearly tangent, and it ends with four inequalities that a computer verifies in exact integer arithmetic. The dependence of the stationary law on arbitrary probabilities is studied in~\cite{PSV}.

\section{From Kittle's idea to \texorpdfstring{$\hrw>2\chi$}{h > 2 chi}}

This section explains the idea of the proof of Theorem~\ref{thm:main}. The complete argument is in~\cite{PSF}. The starting point is due to Kittle. He reduces the existence of a density to a bound at each scale, and obtains that bound from many small random increments inside the product. We keep his reduction and show that a single increment suffices. The entropy above $2\chi$ pays for that one increment. In the outline below we ignore errors that the proof shows to be negligible.

\subsection*{Kittle's reduction: a Sobolev embedding in the scale.}
His reduction can be read as follows. Identify $\RP$ with the circle $\R/\pi\Z$. For $0<r\le1$ let $\nu_r$ be the density obtained by smoothing $\nu$ at scale $r$, that is, by convolving it with the periodized Gaussian of variance $r^2$. Then $\nu_r\to\nu$ weakly as $r\to0$, and $\nu$ has a density exactly when $\nu_r$ converges in $L^1$.

Regard $r\mapsto\nu_r$ as a function of one variable, the scale, with values in $L^1(\RP)$. The one-dimensional Sobolev embedding theorem
\[
 W^{1,1}\big((0,1);L^1(\RP)\big)\ \subset\ C\big([0,1];L^1(\RP)\big)
\]
says that such a function extends continuously to $r=0$ if it and its derivative are integrable. Concretely, $\norm{\nu_b-\nu_a}_1\le\int_a^b\norm{\partial_r\nu_r}_1dr$. Since $\norm{\nu_r}_1=1$, only the derivative matters:
\begin{equation}\label{eq:sobolev}
 \int_0^1\norm{\partial_r\nu_r}_1\,dr<\infty\quad\Longrightarrow\quad\nu\ \text{is absolutely continuous}.
\end{equation}
The embedding is applied in the scale and not in space. It asks for no smoothness of $\nu$ in space, and it gives a density in $L^1$ and no more.

Kittle's \emph{detail} of $\nu$ at scale $r$ is this derivative, normalized to lie between $0$ and $1$:
\[
 s_r(\nu)=\sqrt{\tfrac{\pi e}8}\;r\,\norm{\partial_r\nu_r}_1 .
\]
In these terms \eqref{eq:sobolev} asks that $\int_0^1s_r(\nu)\,\frac{dr}r$ be finite. It is enough that $s_r(\nu)\le(\log\frac1r)^{-\beta}$ for small $r$ and some $\beta>1$ \cite[Lemma~1.13]{K}. The question becomes how much entropy is needed to make the detail this small.

\subsection*{From many increments to one.}
Kittle writes the random point as
\[
 a_1\exp(u_1)\,a_2\exp(u_2)\cdots a_n\exp(u_n)\,b,
\]
where the $u_i$ are small elements of the Lie algebra that are still random, and independent, once the $a_i$ and $b$ are fixed. To first order they move the point by a sum of independent displacements. Convolution multiplies details, in a suitable sense, so each group of increments contributes a factor smaller than one. To push the detail below $(\log\frac1r)^{-\beta}$ one needs about $\log\log\frac1r$ such factors. The entropy has to pay for all of them, and this is why his criterion asks that $\hrw/\chi$ exceed a large constant, which also depends on the rate of separation.

We use one increment, and we pair it with the point $X$ to which the product is applied. For every $k$ the measure $\nu$ is the law of
\[
 P_kX,\qquad P_k=g_1\cdots g_k,\qquad X\sim\nu\ \text{ independent of }P_k .
\]
We call $P_k$ a \emph{prefix}. By Hochman and Solomyak the law of $X$ has dimension one. This is exactly the borderline, since a measure of dimension one can be singular, so a second source of randomness is needed, but a small one will do. If two independent variables have dimensions that add up to more than one, then the sum of the first and almost every multiple of the second has a density. This is the principle behind Marstrand's projection theorem. It suggests that dimension one from $X$, together with \emph{any} positive dimension from one increment in the prefix, should be enough. A prefix of given length takes finitely many values, so this can only be a guide. What we prove below is its counterpart at a finite scale, a bound for the Fourier energy near one frequency. Any surplus $\hrw-2\chi>0$ provides an increment with such a bound, and this is how the constant comes down to $2$.

It remains to find the increment. We work at scale $r=e^{-N}$ with $N$ large, and call $e^{-N}$ the \emph{wavelength}. In place of the Gaussian we use smooth frequency cutoffs, so the part of $\nu$ at frequencies near $e^N$ plays the role of $s_r(\nu)$.

\subsection*{Where the increment comes from: branching.}
The prefix $P_k$ contracts by about $e^{-2\chi k}$, so moving $P_k$ by a distance $\eta$ in the group moves the point $P_kX$ by about $e^{-2\chi k}\eta$. Let $d$ be a small multiple of $N$, and divide $\PSL$ into cells of size
\[
 \eta_k=e^{2\chi k}\,e^{-N+d}.
\]
Moving the prefix across one cell moves the final point across $e^d$ wavelengths. Divide each cell further into \emph{fine cells} of size $e^{-d/2}\eta_k$. These are still large enough to matter, since crossing one moves the final point across $e^{d/2}$ wavelengths.

Let $V(k)$ be the information that the cell of $P_k$ gives about $P_k$, and $V^+(k)$ the information that its fine cell gives:
\begin{align*}
 V(k)&=-\log\,\mu^{*k}(\text{cell containing }P_k),\\
 V^+(k)&=-\log\,\mu^{*k}(\text{fine cell containing }P_k).
\end{align*}
We say that $P_k$ \emph{branches} if $V^+(k)-V(k)\ge2\kappa d$, where $\kappa>0$ is a small constant. Then the fine cell of $P_k$ holds at most a proportion $e^{-2\kappa d}$ of the mass of its cell. So, given the cell, the place that $P_k$ takes inside it was an unlikely one, at scales that the final point can feel. This says nothing about the other fine cells of the same cell, which may be heavy. We deal with them below, and show that stopping at a prefix that branches gives the increment we are looking for.

\subsection*{Why some prefix must branch.}
Follow $V(k)$ as $k$ grows from a small multiple $k_0$ of $N$ up to nearly $N/(2\chi)$. We test only a bounded number of lengths, separated by a step $m$ proportional to $d$ and slightly less than $d/(8\chi)$. Three facts control $V$, each with probability tending to one and up to errors that are small compared with $N$.
\begin{enumerate}
\item[(a)] \emph{It starts high:} $V(k_0)\approx\hrw k_0$. The cells are tiny when $k$ is small. By exponential separation, different products of length $k_0$ lie in different cells, so all the entropy is visible.
\item[(b)] \emph{It grows at rate at least $2\chi$:} for this step $m$ and every $\epsilon>0$,
\begin{equation}\label{eq:reverse}
 V^+(k+m)\ \ge\ V(k)+(2\chi-\epsilon)\,m .
\end{equation}
\item[(c)] \emph{It ends low:} $V(k)\le 2\chi k+3(N-2\chi k)$. The right side is the logarithm of the number of cells that typical products of length $k$ can reach, because these products lie in a ball of volume about $e^{2\chi k}$ in a group of dimension three. As $2\chi k$ approaches $N$, this bound comes down to $2\chi k$.
\end{enumerate}

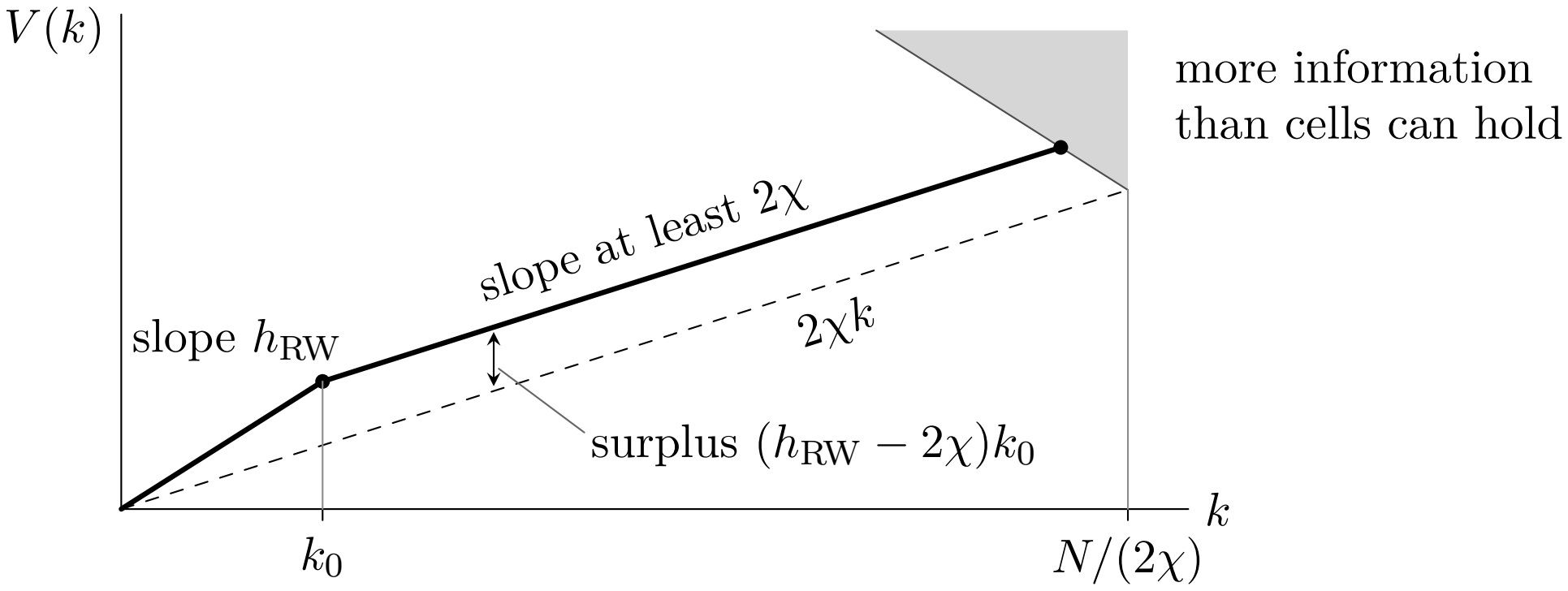
\begin{figure}[ht]
\centering
\begin{tikzpicture}[x=8.2cm,y=2.6cm,line cap=round,line join=round]
\fill[black!16] (0.75,1.5)--(1,1)--(1,1.5)--cycle;
\draw[black!70] (0.75,1.5)--(1,1);
\draw[dashed] (0,0)--(1,1);
\draw[very thick] (0,0)--(0.2,0.4)--(0.9333,1.1333);
\fill (0.2,0.4) circle (1.7pt);
\fill (0.9333,1.1333) circle (1.7pt);
\draw (0,1.55)--(0,0)--(1.06,0);
\draw (0.2,0)--(0.2,-0.035) node[below] {$k_0$};
\draw (1,0)--(1,-0.035) node[below] {$N/(2\chi)$};
\draw[black!45,thin] (0.2,0)--(0.2,0.4);
\draw[black!45,thin] (1,0)--(1,1);
\node[right] at (1.06,0) {$k$};
\node[left] at (0,1.5) {$V(k)$};
\node at (0.115,0.53) {slope $\hrw$};
\node[rotate=17.6,above] at (0.53,0.735) {slope at least $2\chi$};
\node[rotate=17.6,below] at (0.70,0.69) {$2\chi k$};
\draw[<->,>=stealth] (0.37,0.385)--(0.37,0.555);
\draw[black!60,thin] (0.375,0.44)--(0.46,0.24);
\node[right] at (0.45,0.2) {surplus $(\hrw-2\chi)k_0$};
\node[right,align=left] at (1.03,1.3) {more information\\ than cells can hold};
\end{tikzpicture}
\caption{The count that forces branching. If no prefix branched, the visible information $V(k)$ would follow the thick line or lie above it. It would enter the shaded region, where there are too few cells to hold it.}
\label{fig:count}
\end{figure}

Suppose that no tested prefix branches. Then $V^+$ exceeds $V$ by less than $2\kappa d$ at each test, and (b) says that $V$ grows by at least $(2\chi-\epsilon)m-2\kappa d$ per step. By (a) it starts above the line $2\chi k$, by the surplus $(\hrw-2\chi)k_0$. The number of tests is bounded, so if $\epsilon$ and $\kappa$ are small enough, all the losses together cost less than a third of the surplus. If the last length is close enough to $N/(2\chi)$, then (c) leaves room for less than another third. This is a contradiction, so some tested prefix branches (Figure~\ref{fig:count}).

\subsection*{Why each letter adds $2\chi$.}
Fact (b) is the main new ingredient. We call it the reverse information inequality, because it comes from running the product backwards. Let $Q$ be the product of the $m$ new letters, so that $P_{k+m}=P_kQ$. The fine cell of $P_kQ$ reveals two separate things.

\emph{It reveals $2\chi m$ units about $Q$.} Fix a point $z\in\RP$ and look at
\[
 (P_kQ)^{-1}z=Q^{-1}(P_k^{-1}z).
\]
The map $Q^{-1}$ sends almost all of $\RP$ into one interval of length about $e^{-2\chi m}$, and the position of this interval depends only on $Q$. The point itself is distributed almost exactly like the stationary measure of the inverse walk. That measure also has dimension one, by Hochman and Solomyak, so a typical interval of length $e^{-2\chi m}$ has mass about $e^{-2\chi m}$. Finding out which interval occurred is worth $2\chi m$ units of information.

\emph{It reveals the cell of $P_k$.} Once $Q$ is known, we recover $P_k$ by multiplying by $Q^{-1}$. This magnifies errors by at most about $e^{2\chi m}$, and the cells themselves have grown by the same factor from $\eta_k$ to $\eta_{k+m}$. Since $4\chi m<d/2$, both losses are absorbed by the passage from cells to fine cells. So the fine cell of $P_kQ$ leaves only boundedly many choices for the cell of $P_k$. This is worth another $V(k)$ units.

The first part concerns only $Q$ and the second only $P_k$, so they add up, and this gives~\eqref{eq:reverse}. To make this rigorous, \cite{PSF} replaces $P_k^{-1}z$ by an independent point $Y_-$ with the inverse stationary law. With high probability $Q^{-1}Y_-$ and $Q^{-1}(P_k^{-1}z)$ are within about $e^{-2\chi m}$ of each other, and the law of $Q^{-1}Y_-$ is exactly stationary. One then bounds the probability of the fine cells for which~\eqref{eq:reverse} fails and sums over them.

\subsection*{One increment is enough.}
Stop at the first tested length at which the prefix branches, and call this prefix $P$. The decision to stop looks only at the prefix, so the letters after it are still independent, and they supply an independent point $X\sim\nu$.

\emph{The stopped prefix is spread out inside its cell.} Fix a tested length. Let $p$ be the law of the product of that length, and let $q\le p$ be the part of $p$ carried by the paths that stop there for the first time. Discard every cell $D$ with $q(D)<e^{-\kappa d}p(D)$. For each length this costs at most $e^{-\kappa d}$ of the total mass. Now let $E$ be a fine cell with $q(E)>0$ in a remaining cell $D$. Some path stops in $E$, so $p(E)\le e^{-2\kappa d}p(D)$ by the definition of branching. Hence
\[
 q(E)\ \le\ p(E)\ \le\ e^{-2\kappa d}p(D)\ \le\ e^{-\kappa d}q(D).
\]
Heavy fine cells do no harm, because no path stops in them. Condition on stopping in $D$, and write $\eta$ for the size of $D$. Then
\[
 P=F\exp(\eta U),
\]
where $F$ is fixed and $U$ is a bounded random element of the Lie algebra. A ball of radius $e^{-d/2}$ meets a bounded number of fine cells, so it contains $U$ with probability at most a constant times $e^{-\kappa d}$.

\emph{The sum of two terms.} Use the letters after $P$ in two groups. The first group determines a point $x$ and a number $\lambda$, and the remaining letters a variable $Y$, such that $X\approx x+\eta\lambda Y$. To first order,
\[
 PX\ \approx\ Fx+F'(x)\,\eta\,\big(L_x(U)+\lambda Y\big),
\]
where $L_x(U)$ is the velocity at $x$ of the flow generated by $U$. The factor $F'(x)\,\eta$ is about $e^d$ wavelengths, up to small exponential losses, so the relevant frequencies of the bracket are those near $e^d$. The bracket has two terms in place of Kittle's many, and there is one energy bound for each.
\begin{itemize}
\item The energy of $L_x(U)$ in this band, averaged over $x\sim\nu$, is at most $e^{(1-\gamma)d}$ for some $\gamma>0$. This follows from the ball bound for $U$. It is the gain from branching.
\item At each frequency in the band, the squared Fourier transform of $\lambda Y$, averaged over $\log\lambda$ with respect to length, is at most $e^{-(1-\epsilon)d}$ for every $\epsilon>0$. This follows from the dimension of $\nu$, after a small part of the mass of $Y$ is discarded.
\end{itemize}
If the two averages can be taken separately, the energy of the sum is at most $e^{-(\gamma-\epsilon)d}$, which is small once $\epsilon<\gamma$. The losses and exceptional sets are accounted for in \cite[Section~4]{PSF}. Without branching we would have $\gamma=0$ and no gain, which is the borderline case described above.

\emph{The joint estimate.} It is not enough that $\lambda$ is random, because $x$ and $\lambda$ come from the same letters and could be tied to each other. What is needed is a bound for the pair. The spectral gap estimates of Li~\cite{Li} give \cite[(13)]{PSF}, for all intervals $I$ and $I'$ of length $w=e^{-10d}$,
\[
 \Pr\big(x\in I,\ \log\lambda\in I'\big)\ \le\ C\,w\,\nu(3I)+\text{an exponentially small error},
\]
where $3I$ is the interval with the same center and three times the length. So at this scale the law of $(x,\log\lambda)$ is at most a constant times the product of $\nu$ and length. The Fourier integrand is nearly constant on such small rectangles, so the average over the letters is bounded by the two separate averages.

\subsection*{Getting a rate.}
The ergodic theorem and the dimension theorem used above come without rates, so we know only that the probability of finding a branching prefix tends to one. The Sobolev step needs a rate that is integrable over all scales. If no prefix branches, keep the letters read so far as a fixed outer factor and repeat the argument with a new block of letters. A schedule fixed in advance leaves room for at least $c_0\log N$ independent attempts, for some $c_0>0$, all at logarithmic scales of size at least $N^{3/4}$. If $u_N$ bounds the probability that a single attempt fails, then $u_N\to0$, and all of them fail with probability at most
\[
 u_N^{\,c_0\log N}=O(N^{-A})\qquad\text{for every }A>0 .
\]
The discarded cells and the smoothing step cost less than this. This gives the bound in Theorem~\ref{thm:main}. Since $N=\log\frac1r$, this is Kittle's condition $(\log\frac1r)^{-\beta}$ for every $\beta$. Take $N=j\log2$ and $A>1$. The dyadic pieces of $\nu$ are then summable in $L^1$, which is the discrete form of~\eqref{eq:sobolev}, and together with the low frequencies they add up to $\nu$. So $\nu$ has a density in $L^1$.

\section{How the proofs were found}

These are AI proofs. They come from a project on AI systems working on open problems in mathematics. We chose the problems and directed the work, and J.~Paik contributed to the formulation of the problem and the choice of proof strategies for Theorem~\ref{thm:main}. Over a hundred AI agents, OpenAI Codex and Anthropic Claude, took part. They developed arguments, sought counterexamples, checked cited theorems against their hypotheses, audited one another's proofs and wrote text. In particular they worked out the reverse information inequality~\eqref{eq:reverse}, the choice of the stopping prefix and the Fourier estimates. For Theorem~\ref{thm:holder}, Codex agents proposed the argument for the exponent $\frac1{100}$ and wrote the verification programs, and separate Claude sessions examined both.

The agents shared a memory, Math Brain \cite{MB,MBP}, within the Brain Framework~\cite{BF}. It kept the arguments, the abandoned variants, the calculations and the objections raised in audits, so that each agent started from the work of those before it. The final review of the proof of Theorem~\ref{thm:main} consisted of three preliminary readings and ten further audits by Codex agents.

These checks do not constitute peer review, and no proof assistant was used. We publish the full proofs and the verification code, and we invite scrutiny of both.

\section{What remains}

\begin{enumerate}
\item \emph{Separation.} Does Theorem~\ref{thm:main} hold without exponential separation?
\item \emph{The critical case.} What happens when $\hrw=2\chi$? The proof gives nothing when the surplus in Figure~\ref{fig:count} vanishes.
\item \emph{Regularity.} Theorem~\ref{thm:main} gives a density in $L^1$ and no more. Does a larger ratio $\hrw/(2\chi)$ force a density in $L^p$ for some $p>1$, or a continuous one? For barycentric subdivision the ratio exceeds $7$ and we know the exponent $\frac1{100}$. Is that density Lipschitz, or smooth?
\item \emph{Orientation.} Is there a version of Theorem~\ref{thm:main} for $\PGL$? The reduction in the proof of Theorem~\ref{thm:bary} uses the symmetry of equal weights.
\end{enumerate}

\section*{Acknowledgments}
We thank Samuel Kittle and Curtis McMullen for helpful discussions and comments.

The question on barycentric subdivision is due to Curtis McMullen and to Persi Diaconis and Laurent Miclo. The entropy threshold comes from the dimension theorem of Michael Hochman and Boris Solomyak, which is also used in the proof of Theorem~\ref{thm:main}. The reduction to a bound at each scale, with which Section~3 begins, is due to Samuel Kittle, and his work was the starting point for ours.

\section*{Funding}
Y.~Shmalo was supported by the European Research Council (ERC) under the European Union's Horizon Europe research and innovation program (grant agreement No.~101041711), by the Simons Foundation as part of the Collaboration on the Mathematical and Scientific Foundations of Deep Learning, by Convex Nexus Capital, by the Israel Science Foundation (grant number 2258/19 and ISF Grant 4101/25), and by Axia through the BRAG Research Partnership. The project received computational resources from Google Cloud through its education credits program (credit 530550103).

\section*{Declaration of competing interest}
Y.~Shmalo holds equity in Convex Nexus Capital and has a management role at Convex Nexus Capital, which is included in the funding declaration above.

\section*{Data and code availability}
The papers containing the proofs are deposited at the addresses in the references. The code for the exact verification used in Theorem~\ref{thm:holder} is at \url{https://github.com/yspennstate/barycentric-density-one-hundredth}. The curve in Figure~\ref{fig:density} is a numerical illustration and is not used in any proof.

\section*{Declaration of generative AI and AI-assisted technologies}
These results are part of a research project on the use of AI to prove mathematical results. The authors directed the work. J.~Paik contributed to the problem formulation and choice of proof strategies for Theorem~\ref{thm:main}. OpenAI Codex and Anthropic Claude developed arguments, sought counterexamples, checked proofs and wrote text using Math Brain~\cite{MB,MBP} and the Brain Framework~\cite{BF}. An Anthropic Claude agent drafted this announcement and supplied the deduction of Theorem~\ref{thm:bary} from Theorem~\ref{thm:main}. OpenAI Codex revised the announcement with additional checks by Claude. The declarations in \cite{PSF,PSD,PSH} detail the work on the full papers. These checks do not constitute peer review. The authors take responsibility for the content.

\end{document}